\documentclass[10pt]{article}

\usepackage[a4paper,margin=0.95in]{geometry}
\usepackage{amsmath,amssymb,amsthm,amsfonts,amscd}
\usepackage{graphicx}
\usepackage{xcolor}
\usepackage[hidelinks]{hyperref}
\allowdisplaybreaks[1]
\AtBeginDocument{%
  \setlength{\abovedisplayskip}{7pt plus 2pt minus 3pt}%
  \setlength{\belowdisplayskip}{7pt plus 2pt minus 3pt}%
  \setlength{\abovedisplayshortskip}{3pt plus 2pt}%
  \setlength{\belowdisplayshortskip}{5pt plus 2pt minus 2pt}%
}

\newtheorem{theorem}{Theorem}[section]
\newtheorem{lemma}{Lemma}[section]
\newtheorem{corollary}{Corollary}[section]

\newtheorem{remark}{Remark}[section]
\newtheorem{proposition}{Proposition}[section]

\newcommand{\D}{\mathcal D}
\newcommand{\M}{\mathbb{M}_{n}}
\newcommand{\MMM}{\mathbb{M}^{s}_{n,\alpha}}

\DeclareMathOperator{\Real}{Re}
\DeclareMathOperator{\Imag}{Im}

\title{Triangle Inequalities for Sectorial Matrix Sums}
\date{}

\author{Mohammad Alakhrass\\
\small Department of Mathematics, University of Sharjah, Sharjah 27272, UAE\\
\texttt{malakhrass@sharjah.ac.ae}}

\begin{document}

\maketitle

\begin{abstract}
We establish triangle inequalities for sums of sectorial matrices in
terms of their real parts and symmetric power means. We determine the
least multiple of the real part that makes the associated block matrix
positive semidefinite and obtain a sharp operator-norm bound for symmetric power means
of order \(0<p\leq1\). In the quadratic case, the coefficient
\(\min\{\sqrt{2},\sec\alpha\}\) improves the Bourin--Lee bound for
summands with angle \(\alpha<\pi/4\). We also derive singular-value
and unitarily invariant norm inequalities.
\end{abstract}



\section{Introduction}

Let \(\M\) denote the space of complex \(n\times n\) matrices.
For positive definite matrices \(X\) and \(Y\), Bhatia and Grover
\cite{Bhatia-2012} studied the power mean
\[
 M_p(X,Y)=\left(\frac{X^p+Y^p}{2}\right)^{1/p},
 \qquad p\in\mathbb R\setminus\{0\}.
\]
For \(p>0\), the same formula applies to positive semidefinite
matrices. For \(T\in\M\), write \(|T|=(T^*T)^{1/2}\). Applying
the power mean studied by Bhatia and Grover to the pair
\((|T|,|T^*|)\) gives the symmetric power mean introduced by
Bourin and Zhang \cite{BourinZhangSurvey}, namely
\[
 |T|_p=M_p(|T|,|T^*|)
 =\left(\frac{|T|^p+|T^*|^p}{2}\right)^{1/p},
 \qquad p>0.
\]
The cases \(p=1\) and \(p=2\) give the symmetric modulus
\(|T|_{\mathrm{sym}}\) and the quadratic symmetric modulus
\(|T|_{\mathrm{qsym}}\), respectively. The maximal modulus associated
with Olson's spectral order is
\[
 |T|_\vee=\lim_{p\to\infty} (|T|^p+|T^*|^p)^{1/p}.
\]
We also note that
\[
 |T|_{\mathrm{qsym}}^2=(\Real T)^2+(\Imag T)^2.
\]

For \(T_1,\ldots,T_m\in\M\), Bourin and Lee \cite{BL-hybrid}
proved that there is a unitary \(V\) such that
\begin{equation}\label{M-hybrid}
 \left|\sum_{k=1}^m T_k\right|
 \leq \sqrt{2}
 \left(\sum_{k=1}^m |T_k|_{\mathrm{qsym}}\right)
 \#\left(\sum_{k=1}^m V|T_k|_{\mathrm{qsym}}V^*\right),
\end{equation}
where \(\#\) denotes the matrix geometric mean. This is an operator
refinement of Zhang's weak majorization bound \cite{Zhang-2026}.
The coefficient \(\sqrt{2}\) is sharp for arbitrary matrices.
Bourin and Lee also obtained a geometric-mean bound in terms of the
maximal moduli \(|T_k|_\vee\).

We obtain angle-dependent refinements of \eqref{M-hybrid} for
sectorial matrices. The numerical range of \(T\in\M\) is
\(W(T)=\{x^*Tx:\|x\|=1\}\). For \(0\leq\alpha<\pi/2\), let
\(\MMM\) denote the class of matrices whose numerical ranges are
contained in the sector
\[
 S_\alpha=\{z\in\mathbb C:\Re z>0,\
 |\Im z|\leq(\tan\alpha)\Re z\}.
\]
The least such angle is called the sectorial index of \(T\).

Singular-value and norm inequalities for sectorial matrices were
studied in \cite{DruryLin2014,Alakhrass02020,Alakhrass02021}.
Related eigenvalue and determinant inequalities were obtained
in \cite{LiSze2014}.

Theorem~\ref{thm:small-p} treats a single sectorial matrix for
\(0<p\leq1\). It bounds \(|T|_p^p\) by an average involving
geometric means of the real part and its unitary conjugates.
If \(W(T)\subseteq S_\alpha\), the resulting operator-norm bound is
\(\|\,|T|_p\,\|\leq\sec\alpha\,\|\Real T\|\), with equality for
\(T=e^{i\alpha}I\).

Theorem~\ref{thm:least-block-coefficient} identifies the least
coefficient \(\gamma\) for which the block matrix with diagonal blocks
\(\gamma\Real T\) and off-diagonal blocks \(T\) and \(T^*\) is positive
semidefinite. This coefficient is \(\sec\alpha_0\), where \(\alpha_0\)
is the sectorial index of \(T\). Applying this criterion separately to
the summands gives Theorem~\ref{SecTh}, which bounds the modulus of
their sum by the geometric mean of the weighted real-part sum and
its unitary conjugate.

Bourin and Zhang \cite[Problem~8.6]{BourinZhangSurvey} ask for triangle
inequalities and optimal constants for the symmetric power means.
For arbitrary matrices and \(1\leq p\leq\infty\), the author obtained
a geometric-mean bound with the sharp coefficient \(2^{1/p}\)
\cite[Theorem~3.3]{AlakhrassPowerModuli}. In the sectorial setting,
we refine this result by assigning a coefficient to each summand
according to its own sectorial angle. Specifically, suppose
\(W(T_k)\subseteq S_{\alpha_k}\) for \(k=1,\ldots,m\), and let
\(Q\) be a unitary polar factor of \(\sum_{k=1}^m T_k\). Then, for
\(p\geq1\),
\[
 \left|\sum_{k=1}^m T_k\right|
 \leq
 \left(\sum_{k=1}^m c_p(\alpha_k)|T_k|_p\right)
 \#\left(\sum_{k=1}^m c_p(\alpha_k)Q^*|T_k|_pQ\right),
 \qquad
 c_p(\alpha_k)=\min\{2^{1/p},\sec\alpha_k\}.
\]
At \(p=2\), each summand with \(\alpha_k<\pi/4\) has a coefficient
strictly smaller than the Bourin--Lee coefficient \(\sqrt{2}\).
The block estimates also yield weak log-majorization, indexed
singular-value bounds, and inequalities for every unitarily invariant
norm.

\section{Preliminaries}

For Hermitian matrices \(X,Y\in\M\), we write \(X\leq Y\) when
\(Y-X\) is positive semidefinite and \(X<Y\) when \(Y-X\) is positive
definite.
Write \(\lambda_j(X)\) for the eigenvalues of a Hermitian matrix \(X\)
and \(s_j(T)=\lambda_j(|T|)\) for the singular values of \(T\), both in decreasing
order. For decreasing nonnegative vectors \(a,b\), we use
\(a\prec_{w\log} b\) to mean
\(\prod_{j=1}^k a_j\leq\prod_{j=1}^k b_j\) for \(1\leq k\leq n\). We also use \(a\prec_{w} b\) to mean
\(\sum_{j=1}^k a_j\leq\sum_{j=1}^k b_j\) for \(1\leq k\leq n\). It is well known that \(a\prec_{w\log} b\) implies \(a\prec_{w} b\).
We denote an arbitrary unitarily invariant norm by \(|||\cdot\ ||| \)
and the operator norm by \(\|\cdot\|\).

For \(X,Y>0\), the geometric mean is
\[
 X\#Y=X^{1/2}(X^{-1/2}YX^{-1/2})^{1/2}X^{1/2}.
\]
For positive semidefinite \(X,Y\), the mean is defined by taking the
limit of \((X+\varepsilon I)\#(Y+\varepsilon I)\) as
\(\varepsilon\downarrow0\). We use its joint monotonicity, the bound
\(X\#Y\leq(X+Y)/2\), and the factorization \(X\#Y=X^{1/2}QY^{1/2}\)
for some unitary \(Q\in\M\). We also use its characterization as the
largest Hermitian \(Z\) for which
\(\left(\begin{smallmatrix}X&Z\\ Z&Y\end{smallmatrix}\right)\geq0\).

For \( T \in\M\), define
\[
 \D(T)=\left\{P\geq0:\begin{pmatrix}P& T \\ T^*&P\end{pmatrix}\geq0\right\}.
\]

\begin{proposition}\label{prop:block-properties}
Let \(T\in\M\). The following properties hold.
\begin{enumerate}
\item If \(P>0\), then
\[
P\in\D(T)
\quad\Longleftrightarrow\quad
\|P^{-1/2}TP^{-1/2}\|\leq 1.
\]
\item If \(P\geq |T|\) and \(P\geq |T^*|\), then \(P\in\D(T)\).
\item  $\D(T)$ is upward closed with respect to the Loewner order. If \(P\in\D(T)\) and \(R\geq P\), then \(R\in\D(T)\).
\item If \(P_k\in\D(T_k)\) for \(k=1,\ldots,m\), then
\(
\sum_{k=1}^m P_k\in\D\left(\sum_{k=1}^m T_k\right)
\).
\end{enumerate}
\end{proposition}

\begin{proof}
For \(P>0\), the Schur complement gives
\[
\begin{pmatrix} P&T\\ T^*&P \end{pmatrix}\geq0
\quad\Longleftrightarrow\quad
P-T^*P^{-1}T\geq0.
\]
Conjugating the latter inequality by \(P^{-1/2}\) gives the
operator-norm criterion in \textup{(1)}.

For \textup{(2)}, write \(T=U|T|\) with \(U\) unitary. Since
\(|T^*|=U|T|U^*\), we have
\[
\begin{pmatrix}
|T^*| & T\\
T^*   & |T|
\end{pmatrix}
=
\begin{pmatrix} U\\ I \end{pmatrix}
|T|
\begin{pmatrix} U^*&I \end{pmatrix}
\geq0.
\]
Adding \(\operatorname{diag}(P-|T^*|,P-|T|)\) gives the positive
block matrix required for \(P\in\D(T)\).

For \textup{(3)}, add \(\operatorname{diag}(R-P,R-P)\) to the
positive block defining \(P\in\D(T)\). Finally, \textup{(4)} follows
by summing the positive block matrices defining \(P_k\in\D(T_k)\).
\end{proof}

\begin{proposition}\label{prop:block-consequences}
Let \(T\in\M\) and let \(U\) be a unitary polar factor of \(T\).
If \(P\in\D(T)\), then
\[
|T|\leq P\#(U^*PU)\leq \frac{P+U^*PU}{2},
\qquad
s(T)\prec_{w\log}s(P).
\]
Consequently, \(|||T|||\leq|||P|||\) for every unitarily invariant norm.
Moreover, for \(i,j\geq1\) with \(i+j-1\leq n\),
\[
s_{i+j-1}(T)\leq \sqrt{s_i(P)s_j(P)}.
\]
\end{proposition}

\begin{proof}
Conjugation of the block defining \(P\in\D(T)\) by
\(\operatorname{diag}(I,U)\) yields
\[
\begin{pmatrix} P&|T|\\ |T|&U^*PU\end{pmatrix}\geq0.
\]
The maximal characterization of the geometric mean gives
\(|T|\leq P\#(U^*PU)\), and the arithmetic--geometric mean
inequality gives the upper bound.

Set \(G=P\#(U^*PU)\). Since
\(G=P^{1/2}V(U^*PU)^{1/2}\) for some unitary \(V\), and \(U^*PU\)
has the same singular values as \(P\), the singular-value product
inequalities give
\[
s(G)\prec_{w\log}s(P),
\qquad
s_{i+j-1}(G)\leq\sqrt{s_i(P)s_j(P)}.
\]
These bounds pass to \(T\) because \(|T|\leq G\). The norm inequality
follows from weak log-majorization.
\end{proof}

\begin{proposition}
For \(T\in\M\), the symmetric power mean \(|T|_p\) is increasing
in the Loewner order for \(p\geq1\). If \(1\leq p\leq q\), then
\[
|T|_{\mathrm{sym}} \leq |T|_p \leq |T|_{q}.
\]
\end{proposition}

\begin{proof}
For \(1\leq p\leq q\), the function \(f(t)=t^{p/q}\) is operator
concave, so
\[
\frac{f(|T|^q)+f(|T^*|^q)}{2}
\leq f\left(\frac{|T|^q+|T^*|^q}{2}\right).
\]
Equivalently,
\[
\frac{|T|^p+|T^*|^p}{2} \leq \left( \frac{|T|^q+|T^*|^q}{2}  \right)^{p/q}.
\]
The result follows because \(t\mapsto t^{1/p}\) is operator monotone
for \(p\geq1\).
\end{proof}

\begin{proposition}
Let \(T\in\M\). Then
\begin{enumerate}
\item
$
|\Real T|\leq |T|_p \text{ and } |\Imag T|\leq |T|_p
$ for every \(p\geq2\).

\item
If \(\Real T\geq0\), then \(\Real T\leq |T|_p\) for every \(p\geq1\).

\end{enumerate}
\end{proposition}

\begin{proof}
Both \(|\Real T|^2\) and \(|\Imag T|^2\) are bounded above by
\(|\Real T|^2+|\Imag T|^2\). By operator monotonicity of the square root,
\[
|\Real T|\leq |T|_{\mathrm{qsym}},\qquad
|\Imag T|\leq |T|_{\mathrm{qsym}}.
\]
The first assertion follows from the monotonicity of \(|T|_p\) in \(p\).

For the second assertion, evaluate the quadratic form of the positive block
\(\left(\begin{smallmatrix}|T^*|&T\\T^*&|T|\end{smallmatrix}\right)\)
at \((x,-x)\). This gives
$
|T|+ |T^*| - T- T^* \geq 0
$
and hence
\[
\Real  T \leq \frac{|T|+|T^*|}{2} = |T|_{\mathrm{sym}}.
\]

Monotonicity of \(|T|_p\) in \(p\) gives the second assertion.
\end{proof}

\section{Sectorial Matrices}
Write \(T=A+iB\), where \(A=\Real T=(T+T^*)/2\) and
\(B=\Imag T=(T-T^*)/(2i)\) are Hermitian.

\begin{theorem}\label{thm:small-p}
Let $T=A+i B \in \MMM$, and let \(U\) be its unitary polar factor. For $0<p\leq1$,
\[
|T|^p_{p} \leq  \sec^p(\alpha) \left( \frac{  \left( A \# U^* A U \right)^p + \left( A \# U A U^* \right)^p}{2} \right).
\]
Moreover,
\begin{align*}
\| \, |T|_{p} \, \|    & \leq  \sec(\alpha)  \left \| \left( \frac{  \left( A \# U^* A U \right)^p + \left( A \# U A U^* \right)^p }{2} \right)^{1/p} \right \| \\
& \leq  \sec(\alpha)  \left \| \frac{   (A \# U^* A U) +  A \# U A U^*  }{2} \right \| \\
& \leq  \frac{\sec(\alpha) }{4}  \left \|2A + U^* A U +  U A U^* \right \|  \\
& \leq  \sec(\alpha) \| A \|.
\end{align*}
\end{theorem}

\begin{proof}
The adjoint \(T^*\) lies in the same sector and has polar decomposition
\(T^*=U^*|T^*|\). Applying Theorem~\ref{SecTh} to each matrix with one
summand gives
\[
|T| \leq \sec(\alpha) \left( A \# U^* A U \right), \quad \text{and} \quad |T^*| \leq \sec(\alpha) \left( A \# U A U^* \right).
\]
Since \(t\mapsto t^p\) is operator monotone for \(0<p\leq1\), we have
\[
|T|^p \leq \sec^p(\alpha) \left( A \# U^* A U \right)^p, \quad \text{and} \quad |T^*|^p \leq \sec^p(\alpha) \left( A \# U A U^* \right)^p,
\]
and hence
\[
|T|^p_{p}= \frac{|T|^p+|T^*|^p}{2}  \leq \sec^p(\alpha)  \left[  \frac{\left( A \# U^* A U \right)^p + \left( A \# U A U^* \right)^p  }{2} \right].
\]
For the first norm inequality, note that if \(0\leq X\leq Y\) and \(r>0\),
then for \(j=1,\ldots,n\)
\[
\lambda_j(X^r)= \lambda_j(X)^r \leq \lambda_j(Y)^r=\lambda_j(Y^r).
\]
The second inequality follows from eigenvalue monotonicity of matrix
power means \cite{Bhatia-2012}. The remaining bounds follow from the
arithmetic--geometric mean inequality and unitary invariance.
\end{proof}

\begin{corollary}\label{cor:small-p}
If $T \in \MMM$, then for $0 < p \leq 1$
\[
\| \, |T|_p  \,  \| \leq  \sec(\alpha) \| \Real (T) \|.
\]
Moreover, the constant $\sec(\alpha)$ is sharp.
\end{corollary}
\begin{proof}
The inequality follows from Theorem~\ref{thm:small-p}. For sharpness,
take \(T=e^{i\alpha}I\). Then \(|T|_p=I\) and
\(\Real T=\cos(\alpha)I\), so equality holds.
\end{proof}

\begin{remark}[The limit as \(p\downarrow0\)]
For positive definite \(X,Y\), the power means studied by Bhatia and
Grover \cite{Bhatia-2012} satisfy
\[
 \lim_{p\downarrow0}M_p(X,Y)
 =\exp\left(\frac{\log X+\log Y}{2}\right).
\]
For a sectorial matrix \(T\), this gives
\[
 |T|_0:=\lim_{p\downarrow0}|T|_p
 =\exp\left(\frac{\log|T|+\log|T^*|}{2}\right).
\]
With \(A\) and \(U\) as in Theorem~\ref{thm:small-p}, set
\(A_1=A\#(U^*AU)\) and \(A_2=A\#(UAU^*)\). Taking \(p\downarrow0\)
in the norm inequalities of that theorem gives
\begin{align*}
 \|\,|T|_0\,\|
 &\leq \sec\alpha
  \left\|\exp\left(\frac{\log A_1+\log A_2}{2}\right)\right\|\\
 &\leq \sec\alpha\left\|\frac{A_1+A_2}{2}\right\|
 \leq \frac{\sec\alpha}{4}\|2A+U^*AU+UAU^*\|
 \leq \sec\alpha\,\|A\|.
\end{align*}
The bound \(\|\,|T|_0\,\|\leq\sec\alpha\,\|A\|\) is sharp, with
equality for \(T=e^{i\alpha}I\).

For the first inequality of Theorem~\ref{thm:small-p}, write
\[
 |T|_p^p=\frac{|T|^p+|T^*|^p}{2}
 \leq \frac{(\sec\alpha\,A_1)^p+(\sec\alpha\,A_2)^p}{2}.
\]
Subtract \(I\) from both sides and divide by \(p>0\). We can then
apply \((X^p-I)/p\to\log X\) to each of the four fixed positive
definite matrices in the display. Letting \(p\downarrow0\) gives
\[
 \log|T|_0
 =\frac{\log|T|+\log|T^*|}{2}
 \leq \frac{\log(\sec\alpha\,A_1)+\log(\sec\alpha\,A_2)}{2}
 =(\log\sec\alpha)I+\frac{\log A_1+\log A_2}{2}.
\]
\end{remark}

\begin{theorem}\label{thm:least-block-coefficient}
Let \(T=A+iB\in\M\), where \(A>0\).
Set \(C=A^{-1/2}BA^{-1/2}\). For \(\gamma>0\),
\[
\gamma \Real (T) \in \D(T) \quad\Longleftrightarrow\quad \gamma \geq \sqrt{1+ s^2_1(C)}.
\]
If \(W(T)\subseteq S_\alpha\), then \(\sec\alpha\,A \in \D(T)\).
If $\alpha_0$ is the sectorial index of \(T\), then
\[
\min\{\gamma>0:\gamma\,\Real T\in\D(T)\}=\sec\alpha_0.
\]
\end{theorem}

\begin{proof}
By the definition of \(\D(T)\)
and congruence by \(\operatorname{diag}(A^{-1/2},A^{-1/2})\),
we have
\[
\begin{aligned}
\gamma A\in \D(T)
&\iff
\begin{pmatrix}
\gamma A & T\\
T^* & \gamma A
\end{pmatrix}\geq 0\\
&\iff
\begin{pmatrix}
\gamma I & I+iC\\
I-iC & \gamma I
\end{pmatrix}\geq 0\\
&\iff \gamma^2 I\geq (I-iC)(I+iC)=I+C^2 \\
&\iff \gamma\geq \|I+iC\|=\sqrt{1+s_1(C)^2}.
\end{aligned}
\]

To compute the sectorial index, substitute \(y=A^{1/2}x\) to obtain
\[
\tan\alpha_0
=\sup_{x\ne 0}\frac{|x^*Bx|}{x^*Ax}
=\sup_{y\ne 0}
  \frac{|y^*A^{-1/2}BA^{-1/2}y|}{y^*y}
=\|A^{-1/2}BA^{-1/2}\|=s_1(C).
\]
Hence the least coefficient is \(\sqrt{1+s_1(C)^2}=\sec\alpha_0\).
\end{proof}

\begin{theorem} \label{SecTh}
Suppose $T_j \in \mathbb{M}^{s}_{n,\alpha_j} $ for \(j=1,\ldots,m\). Let \(Q\) be a unitary polar factor of \(\sum_{j=1}^m T_j\). Then
\begin{align*}
\left|\sum_{k=1}^{m} T_k \right| &\leq \left( \sum_{k=1}^{m}  \sec(\alpha_k) \Real (T_k) \right)  \# \left( \sum_{k=1}^{m}  Q^*\sec(\alpha_k) \Real (T_k) Q  \right) \\
& \leq  \sum_{k=1}^{m}  \sec(\alpha_k) \left( \frac{ \Real (T_k) + Q^* \Real (T_k) Q}{2}  \right).
\end{align*}

\end{theorem}

\begin{proof}
Theorem~\ref{thm:least-block-coefficient} gives
\(\sec(\alpha_k)\Real T_k\in\D(T_k)\) for each \(k\).
Additivity gives
\[
\sum_{k=1}^m\sec(\alpha_k)\Real T_k\in\D\left(\sum_{k=1}^m T_k\right).
\]
Proposition~\ref{prop:block-consequences} yields both bounds.
\end{proof}

\begin{corollary}
Suppose $T_j \in \MMM$ for \(j=1,\ldots,m\). Let \(Q\) be a unitary polar factor of the sum. Then
\begin{align*}
\left|\sum_{k=1}^{m} T_k \right| &\leq  \sec(\alpha)  \left( \sum_{k=1}^{m}  \Real (T_k) \right)  \# \left( \sum_{k=1}^{m}  Q^*\Real (T_k) Q  \right) \\
& \leq  \frac{\sec(\alpha)}{2}   \sum_{k=1}^{m}  \left( \Real (T_k) + Q^* \Real (T_k) Q \right).
\end{align*}

\end{corollary}

\begin{corollary}\label{cor:common-angle-power}
Suppose $T_j \in \mathbb{M}^{s}_{n,\alpha_j} $ for $j=1,\ldots ,m $. Let \(\alpha=\max_j\alpha_j\), let \(Q\) be a unitary polar factor of the
sum, and let \(p\geq1\). Then
\begin{align*}
\left|\sum_{k=1}^{m} T_k \right| & \leq  \sec(\alpha)  \left( \sum_{k=1}^{m} \Real (T_k) \right)  \# \left( \sum_{k=1}^{m}  Q^*\Real (T_k) Q  \right) \\
& \leq   \sec(\alpha)  \left( \sum_{k=1}^{m} |T_k|_{p} \right)  \# \left( \sum_{k=1}^{m}  Q^*| T_k|_{p} Q  \right) \\
& \leq   \frac{\sec(\alpha)}{2}  \sum_{k=1}^m \left(|T_k|_p+Q^*|T_k|_pQ\right).
\end{align*}
In particular, taking \(p=2\) gives
\begin{equation}\label{BIM}
\left|\sum_{k=1}^{m} T_k \right| \leq \frac{\sec(\alpha)}{2}  \sum_{k=1}^m \left(  |T_k|_{\mathrm{qsym}}+ Q^* |T_k|_{\mathrm{qsym}} Q \right).
\end{equation}
\end{corollary}

\begin{remark}
In \eqref{BIM}, \(\sec\alpha\leq\sqrt{2}\) for
\(0\leq\alpha\leq\pi/4\), with strict inequality for
\(0\leq\alpha<\pi/4\). Thus, for \(\alpha<\pi/4\), the
coefficient is smaller than the coefficient \(\sqrt{2}\) in the
arithmetic-mean form of the Bourin--Lee bound.
\end{remark}

\section{Unitarily Invariant Norms and Singular Values}

The weighted sum of the real parts is an admissible diagonal block
for the sum of the sectorial matrices by
Theorem~\ref{thm:least-block-coefficient} and the additivity in
Proposition~\ref{prop:block-properties}. The following corollaries
apply the singular-value bounds of Proposition~\ref{prop:block-consequences}
to this choice of diagonal block.

\begin{corollary}\label{cor:power-norm}
Suppose $T_j \in \mathbb{M}^{s}_{n,\alpha_j} $ for $j=1,\ldots ,m $. Let \(p\geq1\). Then
\begin{align*}
s \left(\left|\sum_{k=1}^{m} T_k \right| \right) &\prec_{w \log}  s \left( \sum_{k=1}^{m}  \sec(\alpha_k) \Real (T_k) \right)  \\
& \prec_{w \log}  s \left( \sum_{k=1}^{m}  \sec(\alpha_k)|T_k|_p \right).
\end{align*}

Consequently, every unitarily invariant norm satisfies
\begin{align*}
\left|\!\left|\!\left| \left|\sum_{k=1}^{m} T_k \right| \right|\!\right|\!\right| &  \leq    \left|\!\left|\!\left|  \sum_{k=1}^{m}  \sec(\alpha_k) \Real (T_k) \right|\!\right|\!\right| \\
& \leq  \left|\!\left|\!\left|  \sum_{k=1}^{m}  \sec(\alpha_k) |T_k|_p \right|\!\right|\!\right|.
\end{align*}

\end{corollary}

\begin{proof}
Proposition~\ref{prop:block-consequences} gives the first weak
log-majorization bound. The second follows from
\(\Real T_k\leq |T_k|_p\) and eigenvalue monotonicity in the Loewner order. The norm inequalities follow from weak
majorization.
\end{proof}

\begin{corollary}\label{cor:power-singular}
Suppose \(T_k\in\mathbb{M}^{s}_{n,\alpha_k}\) for \(k=1,\ldots,m\)
and \(p\geq1\). For \(i+j-1\leq n\),
\begin{align*}
s_{i+j-1} \left(\left|\sum_{k=1}^{m} T_k \right| \right) & \leq  \sqrt{ s_i \left( \sum_{k=1}^{m}  \sec(\alpha_k) \Real (T_k) \right) s_j \left( \sum_{k=1}^{m}  \sec(\alpha_k) \Real (T_k) \right) }  \\
 & \leq  \sqrt{ s_i \left( \sum_{k=1}^{m}  \sec(\alpha_k) |T_k|_p \right) s_j \left( \sum_{k=1}^{m}  \sec(\alpha_k) |T_k|_p \right) }.
\end{align*}

In particular, for \(2j-1\leq n\),
\begin{align*}
s_{2j-1} \left(\left|\sum_{k=1}^{m} T_k \right| \right) & \leq  s_j \left( \sum_{k=1}^{m}  \sec(\alpha_k) \Real (T_k) \right)\\
 &  \leq  s_j \left( \sum_{k=1}^{m}  \sec(\alpha_k) |T_k|_p \right).
\end{align*}

\end{corollary}

\begin{proof}
Apply the indexed singular-value bound in
Proposition~\ref{prop:block-consequences} with the weighted real-part
sum as the diagonal block. The second inequality follows from
\(\Real T_k\leq |T_k|_p\) and eigenvalue monotonicity. Taking \(i=j\)
gives the remaining inequalities.
\end{proof}

\section{Symmetric Power Means}

\begin{lemma}\label{lem:power-block}
Let $T \in \MMM$ and let $p\geq 1$. Define
\[
c_p(\alpha)=\min\left\{2^{1/p},\sec(\alpha)\right\}.
\]
Then
\[
c_p(\alpha)|T|_p\in\mathcal{D}(T).
\]
\end{lemma}

\begin{proof}
Since
\[
|T|^p\leq |T|^p+|T^*|^p
\]
and the function $t\mapsto t^{1/p}$ is operator
monotone for $p\geq 1$, we have
\[
|T|\leq \left(|T|^p+|T^*|^p\right)^{1/p}
=2^{1/p}|T|_p.
\]
Similarly,
\[
|T^*|\leq 2^{1/p}|T|_p.
\]
Therefore, using the positivity of the block matrix
\[
\begin{pmatrix}
|T^*| & T\\
T^* & |T|
\end{pmatrix},
\]
we obtain
\[
\begin{pmatrix}
2^{1/p}|T|_p & T\\
T^* & 2^{1/p}|T|_p
\end{pmatrix}
\geq
\begin{pmatrix}
|T^*| & T\\
T^* & |T|
\end{pmatrix}
\geq 0.
\]
Consequently,
\[
2^{1/p}|T|_p\in\mathcal{D}(T).
\]

On the other hand, since $T\in\MMM$, we have
\[
\sec(\alpha)\Real T
\in\mathcal{D}(T).
\]
Moreover, for $p\geq 1$, we have
\[
\Real T\leq |T|_p.
\]
By upward closure in the Loewner order,
\[
\sec(\alpha)|T|_p\in\mathcal{D}(T).
\]

Choosing the smaller of the two admissible coefficients gives
\[
c_p(\alpha)|T|_p
=\min\left\{2^{1/p},\sec(\alpha)\right\}|T|_p
\in\mathcal{D}(T).
\]
\end{proof}
\begin{theorem}\label{thm:power-sectorial}
Let $T_k\in\mathbb{M}^{s}_{n,\alpha_k}$, where
$0\leq\alpha_k<\frac{\pi}{2}$, for $k=1,\ldots,m$.
Let $p\geq 1$ and define
\[
c_p(\alpha_k)=\min\left\{2^{1/p},\sec(\alpha_k)\right\}.
\]
Set
\[
P_p=\sum_{k=1}^{m}c_p(\alpha_k)|T_k|_p.
\]
Then
\begin{equation}\label{Thm-power-sectorial}
\left|\sum_{k=1}^{m}T_k\right|
\leq P_p\#(Q^*P_pQ)
\leq \frac{P_p+Q^*P_pQ}{2},
\end{equation}
where \(Q\) is a unitary polar factor of the sum, so
\[
\sum_{k=1}^{m}T_k
=Q\left|\sum_{k=1}^{m}T_k\right|.
\]

In particular,
\[
s\left(\sum_{k=1}^{m}T_k\right)\prec_{w\log}s(P_p).
\]
Consequently, for every unitarily invariant norm,
\[
\left|\!\left|\!\left|\sum_{k=1}^m T_k\right|\!\right|\!\right|
\leq \left|\!\left|\!\left|P_p\right|\!\right|\!\right|.
\]
\end{theorem}

\begin{proof}
Lemma~\ref{lem:power-block} gives \(c_p(\alpha_k)|T_k|_p\in\D(T_k)\)
for each \(k\). By additivity, \(P_p\in\D(\sum_{k=1}^mT_k)\).
Proposition~\ref{prop:block-consequences} now gives all the bounds.
\end{proof}

\begin{remark}
Taking $p=2$ in \eqref{Thm-power-sectorial},
we obtain
\[
c_2(\alpha_k)
=\min\left\{\sqrt{2},\sec(\alpha_k)\right\}.
\]
Since $|T_k|_2=|T_k|_{\mathrm{qsym}}$, it follows that
\begin{align*}
\left|\sum_{k=1}^{m}T_k\right|
&\leq
\left(
\sum_{k=1}^{m}c_2(\alpha_k)|T_k|_{\mathrm{qsym}}
\right)\\
&\quad\# Q^*
\left(
\sum_{k=1}^{m}c_2(\alpha_k)|T_k|_{\mathrm{qsym}}
\right)Q.
\end{align*}

This provides a refinement of the Bourin--Lee
hybrid triangle inequality for sectorial matrices
whenever some of the sectorial angles satisfy
$\alpha_k<\frac{\pi}{4}$.

More generally, \(\sec(\alpha_k)<2^{1/p}\) whenever
\[
\alpha_k<\arccos\left(2^{-1/p}\right).
\]

The optimality of the finite-\(p\) coefficient \(c_p(\alpha_k)\)
for general positive sectorial angles remains open.
\end{remark}

\begin{remark}[The endpoint \(p=\infty\)]
With \(|T|_\vee\) as defined in the introduction, we have
\[
 |T|_p=2^{-1/p}(|T|^p+|T^*|^p)^{1/p}\longrightarrow |T|_\vee,
 \qquad c_p(\alpha)\longrightarrow 1.
\]
Thus Corollaries~\ref{cor:common-angle-power}, \ref{cor:power-norm},
and \ref{cor:power-singular} extend to \(p=\infty\) by replacing
\(|T_k|_p\) with \(|T_k|_\vee\) and retaining the secant factors.
The limits pass through the geometric means because their arguments
are positive definite, and through the singular values, the products
in weak log-majorization, and the norms by continuity.

In Theorem~\ref{thm:power-sectorial}, set
\(P_\infty=\sum_{k=1}^m |T_k|_\vee\). Passing to the limit gives
\[
 \left|\sum_{k=1}^m T_k\right|
 \leq P_\infty\#(Q^*P_\infty Q)
 \leq \frac{P_\infty+Q^*P_\infty Q}{2},
 \qquad
 s\left(\sum_{k=1}^m T_k\right)\prec_{w\log}s(P_\infty).
\]
Weak log-majorization yields the norm bound. At this endpoint,
the geometric-mean bound agrees with the general bound of
\cite[Theorem~3.3]{AlakhrassPowerModuli}.
\end{remark}

\section*{Statements and Declarations}

\paragraph{Funding.}
The author received no funding for this work.

\paragraph{Competing interests.}
The author declares no competing interests.

\paragraph{Data availability.}
No data sets were generated or analysed during this study.

\paragraph{Use of AI-assisted technologies.}
The author used ChatGPT to assist with language editing, \LaTeX{}
formatting, manuscript organization, consistency checks, and
exploratory computations and numerical checks. The author retained full control over the mathematical
development, analysis, and presentation of the results and takes full
responsibility for the content of the publication.

\end{document}